\documentclass[12pt,leqno]{amsart}

\usepackage[T1]{fontenc}
\usepackage{amsmath,amssymb,amsthm,amsfonts}
\usepackage{mathtools}
\usepackage{libertine}
\usepackage[libertine]{newtxmath}
\usepackage[dvipsnames]{xcolor}
\usepackage[inline]{enumitem}
\mathtoolsset{showonlyrefs}
\usepackage{dsfont}

\usepackage[
bookmarksopen=true,
bookmarksdepth=2,
colorlinks=true,
citecolor=red,
pagebackref,
hypertexnames=true
]{hyperref}
\usepackage[msc-links,nobysame,non-sorted-cites,initials]{amsrefs}

\hypersetup{
	pdftitle={Fefferman--Stein type inequalities for Rubio de Francia square functions},
	pdfauthor={Mikel Fl\'orez-Amatriain}
}

\numberwithin{equation}{section}

\newcounter{TheoremCounter}

\theoremstyle{plain}
\newtheorem{theorem}[TheoremCounter]{Theorem}

\newcounter{GenCounter}[section]

\newtheorem{lemma}[GenCounter]{Lemma}
\newtheorem{proposition}[GenCounter]{Proposition}

\theoremstyle{definition}

\newtheorem{remark}[GenCounter]{Remark}

\DeclareMathOperator{\supp}{supp}

\newcommand{\R}{\mathbb{R}}

\newcommand{\Z}{\mathbb{Z}}
\newcommand{\cS}{\mathcal{S}}
\newcommand{\cD}{\mathcal{D}}

\newcommand{\Abs}[1]{\left|#1\right|}

\newcommand{\Norm}[2]{\left\|#1\right\|_{#2}}
\newcommand{\indf}[1]{\mathds{1}_{#1}}

\newcommand{\av}[3]{\langle #1\rangle_{#2,#3}}
\newcommand{\dd}{\,\mathrm{d}}

\def\XXint#1#2#3{{\setbox0=\hbox{$#1{#2#3}{\int}$}%
		\vcenter{\hbox{$#2#3$}}\kern-.5\wd0}}

\title[Fefferman--Stein inequalities for Rubio de Francia square functions]
{Fefferman--Stein type inequalities for Rubio de Francia square functions}

\author[M.\ Fl\'orez-Amatriain]{Mikel Fl\'orez-Amatriain}
\address[M.\ Fl\'orez-Amatriain]{University of the Basque Country,
	Bilbao, Spain}
\email{mikel.florez@ehu.eus}
	
\thanks{The author is partially supported by the Basque Government through grant IT1875-26; by grant PID2024-156267NB-I00 funded by MICIU/AEI/10.13039/501100011033 and cofunded by the European Union;	and by grant PID2023-146646NB-I00 funded by MICIU/AEI/10.13039/501100011033 and FEDER/EU and by ESF+.}

\date{}

\begin{document}
	
	\begin{abstract}
		Rubio de Francia square functions are defined by taking the $\ell^2$-norm of frequency-localized components of a function over a collection of pairwise disjoint intervals. Fefferman--Stein-type inequalities are two-weight estimates, valid for every weight, in which the input weight is obtained by applying a maximal operator to the output weight.
		
		We prove strong-type Fefferman--Stein inequalities for the rough and smooth Rubio de Francia square functions for \(2<p<\infty\), together with weak-type estimates at the endpoint \(p=2\), uniformly over the interval collection. Our proofs use existing pointwise sparse domination results and estimates for the corresponding sparse operators. We use Orlicz maximal operators to define the input weights. For \(p>2\), the growth conditions on the associated Young functions are sharp for the rough square function and for both sparse model operators, and for $p=2$, we rule out strong endpoint inequalities for these operators with input weight $M_Aw$ for every Young function $A$.
	\end{abstract}
	
	\maketitle
	
	\tableofcontents
	
	\section{Introduction}
	\label{sec:introduction}
	
	In this paper we investigate Fefferman--Stein-type inequalities for Rubio de Francia square functions. In general, by Fefferman--Stein-type inequalities, we mean estimates of the form
	\begin{equation}
		\left\| Uf \right\|_{L^p(w)} \lesssim \left\| f \right\|_{L^p(\mathcal{M}w)},
		\label{eq:fefferman-stein-template}
	\end{equation}
	valid for every weight $w$, and where $U$ is some operator and $\mathcal{M}$ is some maximal operator. We recall that a weight is a nonnegative and locally integrable function.
	
	Our goal is to establish \eqref{eq:fefferman-stein-template} for Rubio de Francia square functions. Let $\Omega$ be an arbitrary collection of pairwise disjoint intervals of positive lengths in $\R$. For $\omega\in\Omega$, we define the frequency projection onto $\omega$ by
	\[
	P_{\omega}f(x)
	:=(\indf{\omega}\widehat f)^{\vee}(x)
	=\int_{\omega}\widehat f(\xi)e^{2\pi i x\xi}\dd\xi.
	\]
	The associated \emph{rough Rubio de Francia square function} is
	\begin{equation}
		T^{\Omega}f(x)
		:=\left(\sum_{\omega\in\Omega}\Abs{P_{\omega}f(x)}^2\right)^{1/2}.
		\label{eq:rough-square-function}
	\end{equation}
	We also consider the smooth version of this operator. Fix a sufficiently large integer $D$, and for each interval $\omega$ set
	\[
	\Phi_{\omega}
	:=\left\{\phi\in C_c^{\infty}(\R) \, : \,
	\supp\phi\subset\omega,\,
	\max_{0\leq j\leq D}|\omega|^j
	\Norm{\phi^{(j)}}{L^{\infty}(\R)}\leq1\right\}.
	\]
	We define the \emph{smooth Rubio de Francia square function} by
	\begin{equation}
		G^{\Omega}f(x)
		:=\left(\sum_{\omega\in\Omega}
		\sup_{\phi\in\Phi_{\omega}}
		\Big|\big(\phi\widehat f\,\big)^{\vee}(x)\Big|^2\right)^{1/2}.
		\label{eq:smooth-square-function}
	\end{equation}
	
	Our goal is to establish weak and strong versions of \eqref{eq:fefferman-stein-template} for $U=T^{\Omega}$ and $U=G^{\Omega}$, with constants independent of the weight $w$ and for the \emph{smallest} possible maximal operator $\mathcal{M}$ on the right-hand side. In Subsection~\ref{sec:orlicz-maximal-operators}, we recall the theory of Orlicz maximal operators necessary to formalize this notion of optimality for maximal operators $\mathcal{M}$. Subsection~\ref{SS:sparse} introduces the sparse operators used to get pointwise domination of the Rubio de Francia square functions. In Subsection~\ref{SS:results}, we state the main results of this paper, namely the Fefferman--Stein-type inequalities for $T^{\Omega}$ and $G^{\Omega}$, together with the obstructions that exist for such estimates. We conclude this introductory section by reviewing the historical context of these problems and explaining the relation of our techniques with related results in the literature in Subsection~\ref{SS:historical-context}.
	
	\subsection{Orlicz maximal operators}
	\label{sec:orlicz-maximal-operators}
	
	In this subsection, we describe the basic definitions of Young functions, localized Luxemburg norms, and the associated maximal operators that we will need for our results. For a detailed discussion of these topics see Cruz-Uribe, Martell, and P\'erez~\cite{CMP11}*{Sections~5.2, 5.3, and~5.5}. 
	
	A \emph{Young function} is a continuous, convex, increasing function	$A:[0,\infty)\to[0,\infty)$ such that $A(0)=0$, $A(t)>0$ for $t>0$, and $A(t)\to\infty$ as $t\to\infty$. For $Q$ an interval, the localized Luxemburg norm of $h$ associated with $A$ is defined by
	\begin{equation}
		\Norm{h}{A,Q}
		:=\inf\left\{\lambda>0:
		\frac1{|Q|}\int_Q A\left(\frac{|h(x)|}{\lambda}\right)\dd x
		\leq1\right\}.
		\label{eq:luxemburg-norm}
	\end{equation}
	Then, the maximal operator associated to $A$ is
	\begin{equation}
		M_Ah(x)
		:=\sup_{Q\ni x}\Norm{h}{A,Q},
		\label{eq:orlicz-maximal-operator}
	\end{equation}
	where the supremum is taken over all the intervals $Q$ containing $x$. 
	
	Let's recall some important examples of Young functions and the maximal operators related to them:
	\begin{itemize}
		\item $A(t)=t \quad \implies \quad M_A = M $, where $M$ is the Hardy--Littlewood maximal operator.
		
		\item $A(t)=t^r, \quad \implies \quad M_Ah = M_rh:=(M(|h|^r))^{1/r}$, where $1\le r < \infty$.
		
		\item $ A_{\beta}(t):=t\bigl(\log(e+t)\bigr)^{\beta} \quad \implies \quad M_{L(\log L)^{\beta}}:=M_{A_{\beta}} $, where $\beta\geq0$.
	\end{itemize}
	If for every integer $k\ge 1$, we denote by $M^k$ the $k$-fold composition of $M$ with itself, there holds
	\begin{equation}
		M^k h\simeq_k M_{L(\log L)^{k-1}}h.
		\label{E:maximal-iterates}
	\end{equation}
	
	We say that $A$ is \emph{doubling} if $A(2t)\leq C_A A(t)$ for all
	$t>0$. For $q>1$, we define the integral condition
	\begin{equation}
		\mathcal J_q(A)
		:=\int_1^{\infty}
		\left(\frac{t}{A(t)}\right)^{1/(q-1)}\frac{\dd t}{t}
		<\infty.
		\label{E:bump-condition}
	\end{equation}
	Such conditions arise in the Fefferman--Stein theory of	P\'erez \cites{Perez94,Perez95}; see also Beltran \cite{Beltran18}.	For the logarithmic family above, we have
	\begin{equation}
		\mathcal J_q(A_{\beta})<\infty
		\quad\Longleftrightarrow\quad \beta>q-1.
		\label{E:log-threshold}
	\end{equation}
	On the other hand, for a Young function $A$ with $A(t)/t\to\infty$, we denote by $\overline{A}$ its complementary convex function
	\[
	\overline A(s):=\sup_{t\geq0}\{st-A(t)\}.
	\]
	We also consider the following condition
	\begin{equation}
		\mathcal C_{A}
		:=\sum_{k=1}^{\infty}
		\frac1{\overline A^{-1}(2^{2^k})}
		<\infty.
		\label{E:endpoint-bump}
	\end{equation}
	This condition appears in the work of Domingo-Salazar, Lacey, and Rey \cite{DLR16}, and we will use it to describe weak endpoint estimates. For the logarithmic family above, $\mathcal C_{A_\beta}<\infty$ for every $\beta>0$. For
	\[
	\Phi_\alpha(t):=t\bigl(\log\log(e^e+t)\bigr)^\alpha,
	\qquad \alpha>0,
	\]
	the condition becomes
	\begin{equation}
		\mathcal C_{\Phi_\alpha}<\infty
		\quad\Longleftrightarrow\quad \alpha>1.
		\label{E:log-threshold-C}
	\end{equation}
	These examples are discussed in	\cite{DLR16}*{Corollary~1.8 and Section~3}.
	
	We compare Young functions by their growth at infinity. We write $A\preceq B$
	if there exists a constant $c>0$ such that $A(t)\leq B(ct)$ for all
	sufficiently large $t$. In that case,
	\[
	\Norm{h}{A,Q}\lesssim_{A,B}\Norm{h}{B,Q}
	\qquad \Longrightarrow \qquad
	M_Ah(x)\lesssim_{A,B}M_Bh(x).
	\]
	
	Both conditions \eqref{E:bump-condition} and \eqref{E:endpoint-bump} are
	preserved when the Young function is enlarged. More precisely,
	if $A\preceq B$, then
	\[
	\begin{aligned}
		\mathcal J_q(A)<\infty
		&\quad\Longrightarrow\quad \mathcal J_q(B)<\infty,\\
		\mathcal C_A<\infty
		&\quad\Longrightarrow\quad \mathcal C_B<\infty.
	\end{aligned}
	\]
	Thus, choosing a Young function with slower growth makes the weight	$M_Aw$ in \eqref{eq:fefferman-stein-template} smaller up to constants and gives a stronger estimate. Our goal is therefore to prove Fefferman--Stein estimates under the weakest possible growth assumptions on $A$. For a fixed operator and exponent $p$, smaller values of $q$ in the	hypothesis $\mathcal J_q(A)<\infty$ admit a larger class of Young functions, so proving the estimate for every $A$ in that class	gives a stronger result. At the smooth weak endpoint, we obtain	estimates under the weaker condition $\mathcal C_A<\infty$, which allows still slower growth.

	\subsection{Sparse operators}
	\label{SS:sparse}
	
	In this subsection, we explain the pointwise sparse domination principles for the Rubio de Francia square functions.
	
	Let $0<\eta<1$. We say that a collection $\cS$ of intervals is \emph{$\eta$-sparse}	if there are pairwise disjoint measurable sets $E_Q\subset Q$, $Q\in\cS$, with $|E_Q|\geq\eta|Q|$. For $1\leq r<\infty$ and $Q$ an interval, we denote the localized $L^r$-average of $f$ by
	\[
	\av{f}{r}{Q}:=
	\left(\frac1{|Q|}\int_Q|f(x)|^r\dd x\right)^{1/r}.
	\]
	Then, for $1\leq r<\infty$, we define the sparse operators
	\begin{equation}
		T_{r,\cS}f:=\sum_{Q\in\cS}\av{f}{r}{Q}\indf{Q},
		\qquad
		G_{r,\cS}f:=
		\left(\sum_{Q\in\cS}\av{f}{r}{Q}^{2}\indf{Q}\right)^{1/2}.
		\label{E:sparse-operators}
	\end{equation}
	The pointwise localization results of Di Plinio, Parissis, Roncal, and the author \cite{DFPR25}*{Theorems B and C} imply that for every $f\in L^\infty_c(\R)$ and every collection $\Omega$ of pairwise disjoint intervals, there are sparse families $\cS_T$ and $\cS_G$ satisfying
	\begin{equation}
		T^\Omega f\lesssim T_{2,\cS_T}f,
		\qquad
		G^\Omega f\lesssim_D G_{2,\cS_G}f
		\qquad\text{almost everywhere}.
		\label{E:sparse-domination}
	\end{equation}
	The families are $\eta_0$-sparse for some fixed $0<\eta_0<1$, and they may depend on $f$ and $\Omega$, but the constants do not. Thus, uniform estimates for these sparse operators imply the corresponding estimates for the Fourier square functions. Note that the smooth square function estimates will depend on the large integer $D$; which we assume to be fixed throughout the paper and omit from the notation.
	
	A useful identity regarding $G_{2,\cS}$ is that 
	\begin{equation}
		\bigl(G_{2,\cS}f\bigr)^2=T_{1,\cS}(|f|^2).
		\label{E:square-identity}
	\end{equation}
	Thus we can reduce to estimates for $T_{1,\cS}$ when working with the smooth Rubio de Francia square function since for every $p\geq2$ and every weight $w$, we have
	\begin{equation}
		\Norm{G_{2,\cS}f}{L^p(w)}^2
		=\Norm{T_{1,\cS}(|f|^2)}{L^{p/2}(w)},
		\qquad
		\Norm{G_{2,\cS}f}{L^{p,\infty}(w)}^2
		=\Norm{T_{1,\cS}(|f|^2)}{L^{p/2,\infty}(w)}.
		\label{E:square-identity-Lp}
	\end{equation}

	\subsection{Main results}
	\label{SS:results}
	
	In this subsection, we state our main results for both operators $T^{\Omega}$ and $G^{\Omega}$. As explained by \eqref{E:sparse-domination}, we are reduced to the corresponding estimates for the sparse operators $T_{2,\cS}$ and $G_{2,\cS}$, respectively. Here we focus on the sufficiency results regarding the growth of the Young functions for which these operators satisfy Fefferman--Stein estimates. For each result, we also discuss the optimality of these growth conditions and prove the corresponding necessity results in Section~\ref{S:optimality}. We will indicate the growth ranges for which the estimates remain open.
	
	It is known that the Rubio de Francia operators are not bounded on $L^p(\R)$ for $1<p<2$, uniformly over the frequency intervals $\Omega$, see \cite{RdF85}. We prove strong estimates for $p>2$ and weak estimates for the endpoint $p=2$. The recent counterexample of Shakhmurov and Shahmurov \cite{SS26} implies that the uniform strong endpoint estimate for $T^{\Omega}$ with $M_Aw$ fails for every Young function $A$; see Proposition~\ref{P:opt-no-strong-endpoint-RdF} and Subsection~\ref{SS:historical-context}.
	
	\subsubsection{Strong-type estimates for the rough operator}
	\label{SS:strong-rough}
	
	First, we state strong-type Fefferman--Stein-type estimates for $T^{\Omega}$. The proof of the main estimate in the theorem below refines the argument of Beltran \cite{Beltran18}*{Theorem~4.1} by allowing any intermediate H\"older exponent $r<\rho<p$. This gives the desired estimate in the full range $p>2$.
	
	\begin{theorem}
		\label{T:strong-rough}
		Let $2<p<\infty$ and $A$ be a doubling Young function. If $\mathcal J_p(A)<\infty$, then
		\begin{equation}
			\Norm{T_{2,\cS}f}{L^p(w)}
			\lesssim_{p,A,\eta}\Norm{f}{L^p(M_Aw)}.
			\label{E:rough-strong-sparse}
		\end{equation}
		In particular, for every $\varepsilon>0$,
		\begin{equation}
			\Norm{T_{2,\cS}f}{L^p(w)}
			\lesssim_{p,\varepsilon,\eta}
			\Norm{f}{L^p(M_{L(\log L)^{p-1+\varepsilon}}w)},
			\label{E:rough-strong-sparse-log}
		\end{equation}
		and consequently,
		\begin{equation}
			\Norm{T_{2,\cS}f}{L^p(w)}
			\lesssim_{p,\eta}\Norm{f}{L^p(M^{\lfloor p\rfloor+1}w)}.
			\label{E:rough-strong-sparse-iterate}
		\end{equation}
		The above estimates hold for every weight $w$ and every $\eta$-sparse
		family $\cS$.
		
		Hence, if $\Omega$ is a pairwise disjoint collection of intervals, all three estimates hold for the rough Rubio de Francia square function $T^{\Omega}$ in place of $T_{2,\cS}$. 
	\end{theorem}
	
	The $L(\log L)^{p-1+\varepsilon}$ conclusion of \eqref{E:rough-strong-sparse-log} is a consequence of \eqref{E:log-threshold} and the $M^{\lfloor p\rfloor+1}$ iteration estimate \eqref{E:rough-strong-sparse-iterate} follows from the pointwise estimate \eqref{E:maximal-iterates}, since the smallest integer for which \eqref{E:rough-strong-sparse-log} is valid is $\lfloor p\rfloor$. That these estimates are transferred to $T^{\Omega}$ is due to the pointwise domination \eqref{E:sparse-domination}. It remains to prove \eqref{E:rough-strong-sparse}, which we do in Subsection~\ref{SS:strong-applications} by applying Proposition~\ref{P:strong-sparse} with $r=2$.
	
	Regarding optimality in terms of the growth of $A$, Theorem~\ref{T:strong-rough} is sharp. Indeed, Proposition~\ref{P:opt-necessary-RdF} shows that if $T^{\Omega}$ satisfies the weak version of \eqref{E:rough-strong-sparse}, then $\mathcal J_p(A)<\infty$. By \eqref{E:sparse-domination}, the same necessary condition holds for $T_{2,\cS}$.

	\subsubsection{Strong-type estimates for the smooth operator}
	\label{SS:strong-smooth}
	
	We next state strong-type Fefferman--Stein-type estimates for $G^{\Omega}$. This proof again uses the refinement of Beltran \cite{Beltran18}*{Theorem~4.1}, together with its extension to $r=1$. The identity \eqref{E:square-identity} then completes the proof.

	\begin{theorem}
		\label{T:strong-smooth}
		Let $2<p<\infty$ and $A$ be a doubling Young function. If $\mathcal J_{p/2}(A)<\infty$, then
		\begin{equation}
			\Norm{G_{2,\cS}f}{L^p(w)}
			\lesssim_{p,A,\eta}\Norm{f}{L^p(M_Aw)}.
			\label{E:smooth-strong-sparse}
		\end{equation}
		In particular, for every $\varepsilon>0$,
		\begin{equation}
			\Norm{G_{2,\cS}f}{L^p(w)}
			\lesssim_{p,\varepsilon,\eta}
			\Norm{f}{L^p(M_{L(\log L)^{p/2-1+\varepsilon}}w)},
			\label{E:smooth-strong-sparse-log}
		\end{equation}
		and consequently,
		\begin{equation}
			\Norm{G_{2,\cS}f}{L^p(w)}
			\lesssim_{p,\eta}\Norm{f}{L^p(M^{\lfloor p/2\rfloor+1}w)}.
			\label{E:smooth-strong-sparse-iterate}
		\end{equation}
		The above estimates hold for every weight $w$ and every $\eta$-sparse
		family $\cS$.
		
		Hence, if $\Omega$ is a pairwise disjoint collection of intervals, all three estimates hold for the smooth Rubio de Francia square function $G^{\Omega}$ in place of $G_{2,\cS}$. 
	\end{theorem}
	
	As in the rough case, \eqref{E:smooth-strong-sparse-log} and \eqref{E:smooth-strong-sparse-iterate} are consequences of \eqref{E:log-threshold} and \eqref{E:maximal-iterates}, respectively. Similarly, the pointwise domination \eqref{E:sparse-domination} implies the same estimates for $G^{\Omega}$ in place of $G_{2,\cS}$. The remaining estimate \eqref{E:smooth-strong-sparse} is proved in Subsection~\ref{SS:strong-applications} as an application of Proposition~\ref{P:strong-sparse} with $r=1$ and $p/2$ in place of $p$.
	
	Theorem~\ref{T:strong-smooth} is sharp in terms of the growth of $A$ for the sparse operator $G_{2,\cS}$, since Proposition~\ref{P:opt-necessary-sparse} shows the necessity of $\mathcal J_{p/2}(A)<\infty$. However, whether this condition is also necessary for $G^{\Omega}$ remains open.

	\subsubsection{Weak-type estimates for the rough operator at the endpoint}
	\label{SS:weak-rough}
	
	Next, we move to the weak endpoint estimates, starting with the rough operator $T^{\Omega}$. The proof applies a transfer principle to the strong estimate of Theorem~\ref{T:strong-rough} at a fixed exponent $s>2$ to obtain the weak endpoint. This argument adapts that of Hyt\"onen and P\'erez \cite{HP15}*{Section~5}, using a dyadic Calder\'on--Zygmund decomposition of $|f|^2$ that preserves the relevant averages outside the bad set, together with localization of the Orlicz maximal function; see also Frey and Nieraeth \cite{FN19}*{Section~2}.
	
	\begin{theorem}
		\label{T:rough-endpoint}
		Let \(A\) be a doubling Young function such that \(\mathcal J_s(A)<\infty\) for some \(s>2\). Then,
		\begin{equation}
			\Norm{T_{2,\cS}f}{L^{2,\infty}(w)}
			\lesssim_{s,A,\eta}
			\Norm{f}{L^2(M_Aw)}.
			\label{E:transfer-rough-general}
		\end{equation}
		In particular, for every \(\beta>1\),
		\begin{equation}
			\Norm{T_{2,\cS}f}{L^{2,\infty}(w)}
			\lesssim_{\beta,\eta}
			\Norm{f}{L^2(M_{L(\log L)^\beta}w)}.
			\label{E:transfer-rough-log}
		\end{equation}
		Consequently,
		\begin{equation}
			\Norm{T_{2,\cS}f}{L^{2,\infty}(w)}
			\lesssim_{\eta}
			\Norm{f}{L^2(M^3w)}.
			\label{E:transfer-rough-iterate}
		\end{equation}
		The above estimates hold for every weight $w$ and every $\eta$-sparse
		family $\cS$.
		
		For $\Omega$ a pairwise disjoint collection of intervals, all three estimates also hold with \(T^\Omega\) in place of \(T_{2,\cS}\).
	\end{theorem}
	
	As for the strong case, \eqref{E:transfer-rough-log} and \eqref{E:transfer-rough-iterate} are consequences of \eqref{E:log-threshold} and \eqref{E:maximal-iterates} and the pointwise domination \eqref{E:sparse-domination} justifies the transfer to $T^{\Omega}$. The remaining estimate \eqref{E:transfer-rough-general} is proved in Subsection~\ref{SS:Transfer} by applying the transfer principle of Proposition~\ref{P:transfer-principle}.
	
	Proposition~\ref{P:opt-necessary-RdF} shows that \(\mathcal J_2(A)<\infty\) is necessary for \eqref{E:transfer-rough-general} to hold for $T^{\Omega}$, so the same is true for $T_{2,\cS}$ by \eqref{E:sparse-domination}. Whether \(\mathcal J_2(A)<\infty\) is sufficient at this weak endpoint remains open.
	
	The strong versions of these endpoint estimates fail for the sparse operator $T_{2,\cS}$ by Proposition~\ref{P:opt-no-strong-endpoint}. They also fail for $T^\Omega$ for every Young function $A$, as a consequence of the thin-set concentration theorem of Shakhmurov and Shahmurov \cite{SS26}*{Theorem~1.2}; see
	Proposition~\ref{P:opt-no-strong-endpoint-RdF}.
	
	Recently, Gon\c{c}alves and Lorist~\cite{GL26}*{Theorem~B\textup{(ii)}} have proved a related two-weight endpoint estimate. In particular, they show
	\begin{equation}
		\Norm{T_{2,\cS}f}{L^{2,\infty}(w)}
		\lesssim_\eta [w,v]_{A_1}^{1/2}[w]_{A_\infty}^{1/2}
		\Norm{f}{L^2(v)},
		\label{E:Goncalves-Lorist}
	\end{equation}
	where $[w,v]_{A_1}:=\Norm{Mw/v}{L^\infty}$ and $[w]_{A_\infty}$ is the Fujii--Wilson characteristic. By
	\eqref{E:sparse-domination}, the same bound holds for $T^\Omega$, as stated in \cite{GL26}*{Corollary~C}. For $w\in A_\infty$ with $Mw$ finite almost everywhere and taking
	$v=Mw$, \eqref{E:Goncalves-Lorist} gives
	\[
	\Norm{T_{2,\cS}f}{L^{2,\infty}(w)}
	\lesssim_\eta [w]_{A_\infty}^{1/2}\Norm{f}{L^2(Mw)}.
	\]
	Thus for $A_\infty$ weights one can replace $M^3w$ in \eqref{E:transfer-rough-iterate} by $Mw$, at the cost of the constant $[w]_{A_\infty}^{1/2}$. Theorem~\ref{T:rough-endpoint} uses $M_Aw$	in \eqref{E:transfer-rough-general} and holds for every weight $w$	with a constant independent of $w$. Proposition~\ref{P:opt-necessary-RdF} rules out a uniform bound with $Mw$ over all weights, since
	$\mathcal J_2(A)=\infty$ for $A(t)=t$.

	\subsubsection{Weak-type estimates for the smooth operator at the endpoint}
	\label{SS:weak-smooth}
	
	We finish the main results with the weak endpoint estimate for $G^{\Omega}$. In this case, we use the weaker condition $\mathcal C_{A} <\infty $ from \eqref{E:endpoint-bump}. Here we apply the weak $L^1$ Fefferman--Stein estimate for $T_{1,\cS}$ proved by Domingo-Salazar, Lacey, and Rey \cite{DLR16}*{Section~3} and combine this with \eqref{E:square-identity} to show the estimate for $G_{2,\cS}$.
	
	\begin{theorem}
		\label{T:smooth-endpoint}
		Let $A$ be a Young function with $A(t)/t\to\infty$ such that $\mathcal C_{A}<\infty$. Then,
		\begin{equation}
			\Norm{G_{2,\cS}f}{L^{2,\infty}(w)}
			\lesssim_{\eta}\mathcal C_{A}^{1/2}
			\Norm{f}{L^2(M_{A}w)}.
			\label{E:smooth-endpoint-sparse}
		\end{equation}
		In particular, for every \(\beta>0\),
		\begin{equation}
			\Norm{G_{2,\cS}f}{L^{2,\infty}(w)}
			\lesssim_{\beta,\eta}
			\Norm{f}{L^2(M_{L(\log L)^\beta}w)},
			\label{E:transfer-smooth-log}
		\end{equation}
		and for every $\alpha>1$,
		\begin{equation}
			\Norm{G_{2,\cS}f}{L^{2,\infty}(w)}
			\lesssim_{\alpha,\eta}
			\Norm{f}{L^2(M_{L(\log \log L)^\alpha}w)}.
			\label{E:transfer-smooth-loglog}
		\end{equation}
		The above estimates hold for every weight $w$ and every $\eta$-sparse family $\cS$.
		
		For $\Omega$ a pairwise disjoint collection of intervals, all three estimates also hold with \(G^\Omega\) in place of \(G_{2,\cS}\).
	\end{theorem}
	
	In this case, \eqref{E:transfer-smooth-log} follows since $\mathcal C_{A_\beta}<\infty$ for every $\beta>0$, and \eqref{E:transfer-smooth-loglog} is a consequence of \eqref{E:log-threshold-C}. As always, the estimates for $G^{\Omega}$ follow from \eqref{E:sparse-domination}. The remaining estimate \eqref{E:smooth-endpoint-sparse} is proved in Subsection~\ref{SS:smooth-endpoint}.
	
	We cannot prove whether these estimates are sharp in general. Regarding $G_{2,\cS}$, Proposition~\ref{P:opt-smooth-subcritical} rules out a uniform estimate whenever $A(t)=o(t\log\log(e^e+t))$ as $t\to\infty$.

	\subsection{Past literature and related results}
	\label{SS:historical-context}
	
	The starting point of Fefferman--Stein estimates like \eqref{eq:fefferman-stein-template} is the work of Fefferman and Stein \cite{FS71}, who proved weighted inequalities for the	Hardy--Littlewood maximal operator in their study of its vector-valued extensions. In particular, they proved that for every weight $w$,
	\[
	\begin{aligned}
		\int (Mf)^p w\dd x
		\lesssim_p \int |f|^p Mw\dd x,
		\qquad 1&<p<\infty,\\
		\|Mf\|_{L^{1,\infty}(w)}
		\lesssim \int |f|Mw\dd x.&
	\end{aligned}
	\]
	Next, C\'ordoba and Fefferman \cite{CF76} studied \eqref{eq:fefferman-stein-template} for $U$ a Calder\'on--Zygmund operator. For these operators the strong-type estimate with $Mw$ on the right-hand side fails in general, but they proved it with the larger maximal function $\mathcal{M}=M_r$, for every $r>1$. An important principle here is that $M_rw$ is an $A_1$ weight whenever finite and nontrivial, see Coifman and Rochberg \cite{CR80}, which allows one to use $A_p$ estimates to get inequalities like \eqref{eq:fefferman-stein-template}. However, $M_rw$ is not optimal when $U$ is a Calder\'on--Zygmund operator: Wilson \cite{Wilson89} obtained the smaller majorants $M^{\lfloor p\rfloor+1}w$ for $1<p\le 2$; and P\'erez \cite{Perez94} extended this to $1<p<\infty$, showing that the number of iterations is sharp already for the Hilbert transform. Indeed, his finer Orlicz formulation is the one we follow in this paper, which uses $M_Aw$ under the condition $\mathcal J_p(A)<\infty$.
	
	Sparse domination reduces these questions to uniform estimates for $T_{1,\cS}$; see, for example,~\cite{Lerner16}. For this sparse operator, Hyt\"onen and P\'erez \cite{HP15} proved quantitative strong-type Orlicz estimates and a weak endpoint estimate with $M_{L(\log L)^\varepsilon}w$, with constant $O(\varepsilon^{-1})$ for $0<\varepsilon\leq1$. This quantifies the earlier endpoint estimate of P\'erez~\cite{Perez94}. Domingo-Salazar, Lacey, and Rey~\cite{DLR16} improved the endpoint estimate to the $L(\log\log L)^{1+\varepsilon}$ scale. Their argument proves directly for $T_{1,\cS}$ that if $\mathcal C_A<\infty$, with $\mathcal C_A$ as in \eqref{E:endpoint-bump},
	\[
	\|T_{1,\cS}f\|_{L^{1,\infty}(w)}
	\lesssim_{\eta,A} \int |f|M_Aw \dd x.
	\]
	As for necessary conditions, Reguera and Thiele \cite{RT12} disproved the Muckenhoupt--Wheeden conjecture $H:L^1(Mw)\to L^{1,\infty}(w)$ for the Hilbert transform. Caldarelli, Lerner, and Ombrosi~\cite{CLO17} showed that the estimate with $M_Aw$ fails whenever $A(t)=o(t\log\log(e^e+t))$ as $t\to\infty$. By sparse domination, this already rules out the corresponding estimate for $T_{1,\cS}$; see also \cite{HM17} for a direct sparse counterexample with $Mw$.
	
	Beyond classical singular integrals, Beltran \cite{Beltran18}, building on Di Plinio and Lerner \cite{DL14}, extended strong-type Fefferman--Stein estimates with Orlicz maximal functions to the Carleson operator and to more general maximally modulated Calder\'on--Zygmund operators satisfying suitable unweighted bounds. His proof uses sparse operators with local $L^r$ averages, see also \cites{FN19,NS26} for related weighted estimates. For the operator $T_{2,\cS}$, choosing the input weight $v=Mw$ in the two-weight endpoint bound of Gon\c{c}alves and Lorist~\cite{GL26}*{Theorem~B\textup{(ii)}}, see \eqref{E:Goncalves-Lorist}, gives a weak $(2,2)$ Fefferman--Stein estimate for $w\in A_\infty$, with constant $\lesssim_\eta [w]_{A_\infty}^{1/2}$.

	Moving to Rubio de Francia square functions, $T^{\Omega}$ and $G^{\Omega}$ extend classical Littlewood--Paley square functions from dyadic frequency decompositions to arbitrary collections of	pairwise disjoint intervals. Motivated by questions about Fourier multipliers, Rubio de Francia studied the case where all the frequency intervals have the same length in \cite{RdF83}. In this special case, he proved $L^p(w)$ boundedness for $2\leq p < \infty$ and $w\in A_{p/2}$ and he already pointed out that boundedness was impossible for $p<2$. In \cite{RdF85} he investigated the general case in which $\Omega$ is an arbitrary collection of disjoint intervals, proving boundedness on $L^p(\R)$ for $2\leq p<\infty$ and weighted estimates on $L^p(w)$ for $p>2$ and every $w\in A_{p/2}$. Rubio de Francia also conjectured the strong $L^2(w)$ estimate for $w\in A_1$; see \cite{RdF85}*{Equation (6.4)}. We call this the Rubio de Francia $A_1$ conjecture.
	Shakhmurov and Shahmurov \cite{SS26}*{Theorem~1.1} have recently constructed a counterexample to this conjecture.
	
	Rubio de Francia \cite{RdF89} showed that the conjecture was true for power weights $ w(x)=|x|^{-\alpha}$, $0<\alpha<1$. Kr\'ol \cite{Krol14}*{Theorem B\textup{(ii)}} proved the weak version of the conjecture: $T^\Omega:L^2(w)\to L^{2,\infty}(w)$ for $w\in A_1$. Garg, Roncal, and Shrivastava \cite{GRS21} proved a bilinear sparse domination principle for $T^{\Omega}$ and obtained quantitative strong-type estimates for $p>2$ and weak-type estimates for $p=2$. Di Plinio, Parissis, Roncal and the author \cite{DFPR25} proved pointwise sparse bounds for $T^{\Omega}$ and $G^{\Omega}$, improving the quantitative weak endpoint estimate. In that paper, we also proved the conjecture for even and radially decreasing	$A_1$ weights. For arbitrary $w\in A_1$, Gon\c{c}alves and Lorist~\cite{GL26}*{Corollary~C} prove the sharp quantitative weak-$L^2$ estimate for $T^{\Omega}$. Indeed, they bound the norm of $T^\Omega\colon L^2(w)\to L^{2,\infty}(w)$ by a constant times $[w]_{A_1}^{1/2}[w]_{A_\infty}^{1/2}$, settling the quantitative endpoint question of Garg, Roncal, and Shrivastava~\cite{GRS21}*{Corollary~1.6}.
	
	These developments lead naturally to Fefferman--Stein inequalities for Rubio de Francia square functions with arbitrary weights. As explained for Calder\'on--Zygmund operators, for $p>2$, the known $A_{p/2}$ estimates already give \eqref{eq:fefferman-stein-template} with $\mathcal M=M_r$, $r>1$, by applying them to the $A_1$ majorant $M_rw$; see Lemma~\ref{L:Ai-Aone}. In this paper, we establish finer maximal operator estimates within the Orlicz scale.	The pointwise sparse bounds in \cite{DFPR25} provide the connection between the Rubio de Francia square functions and the Fefferman--Stein theory developed for the sparse operators $T_{2,\cS}$ and $G_{2,\cS}$.
	
	Finally, the strong-type Fefferman--Stein endpoint question is closely related to the Rubio de Francia $A_1$ conjecture. Indeed, a strong $L^2$ Fefferman--Stein estimate for $T^\Omega$ with $M^k w$ on the right would	imply the conjecture, since $M^k w\leq[w]_{A_1}^k w$ for $w\in A_1$. However, these estimates fail for every Young function $A$ with
	input weight $M_Aw$ as a consequence of \cite{SS26}*{Theorem~1.2}; see Proposition~\ref{P:opt-no-strong-endpoint-RdF}. For the sparse operators $T_{2,\cS}$ and $G_{2,\cS}$, Proposition~\ref{P:opt-no-strong-endpoint} gives the same failure
	already for $w=1$.

	\subsubsection{Structure of the paper}
	
	First, we gather some preliminary results in Section~\ref{S:Preliminary} that will be used to prove our main results, such as standard notions about dyadic grids and sparse families in Subsection~\ref{SS:dyadic-sparse}, elementary facts about Young functions and Orlicz maximal functions in Subsection~\ref{SS:Ai-Luxemburg}, and known maximal estimates like the original Fefferman--Stein estimate in Subsection~\ref{SS:strong-maximal}. 
	
	In Section~\ref{S:proof-strong}, we prove the strong-type Fefferman--Stein estimates of Theorems~\ref{T:strong-rough} and~\ref{T:strong-smooth}. We do that by applying a more general result for sparse operators $T_{r,\cS}$ in Subsection~\ref{SS:strong-sparse}. Its application in Subsection~\ref{SS:strong-applications} shows our strong-type results.
	
	Next, in Section~\ref{S:proof-weak} we focus on the weak-type estimates at the endpoint. In this case the proof strategies for the rough and smooth operators are different and we will prove Theorem~\ref{T:rough-endpoint} in Subsection~\ref{SS:Transfer} using a transfer argument and Theorem~\ref{T:smooth-endpoint} in Subsection~\ref{SS:smooth-endpoint} using an estimate for $T_{1,\cS}$.
	
	Finally, in Section~\ref{S:optimality}, we show the necessity results described after the statement of each theorem and the failure of strong endpoint Fefferman--Stein estimates for the Rubio de Francia square function.

	\section{Notation and preliminary results}
	\label{S:Preliminary}
	
	In this section, we summarize some well-known results that will be used in our main proofs. We begin by fixing some general notation and we explain standard statements about dyadic grids and sparse operators in Subsection~\ref{SS:dyadic-sparse}. Then, we show some elementary facts about Young functions and Orlicz maximal functions in Subsection~\ref{SS:Ai-Luxemburg}. Finally, we explain some maximal-function estimates in Subsection~\ref{SS:strong-maximal}.
	
	For a weight $w$ and a measurable set $E\subset\R$, we write $w(E):=\int_E w\dd x$. For $1\leq p<\infty$, we set
	\[
	\Norm{h}{L^p(w)}
	:=\left(\int_{\R}|h|^p w\dd x\right)^{1/p},
	\qquad
	\Norm{h}{L^{p,\infty}(w)}
	:=\sup_{\lambda>0}\lambda\,w(\{|h|>\lambda\})^{1/p}.
	\]
	We denote by $L_c^\infty(\R)$ the space of compactly supported bounded functions, and by $3I$ the concentric triple of an interval $I$. As is standard, we write $X\lesssim Y$ if $X\leq CY$ for some	constant $C>0$, and $X\simeq Y$ if both $X\lesssim Y$ and $Y\lesssim X$, with subscripts indicating dependence on those parameters. Unless explicitly stated otherwise, the constants in our estimates are
	independent of the input function, the weight, the frequency collection $\Omega$, and the sparse family $\cS$.
	
	\subsection{Dyadic grids and sparse families}
	\label{SS:dyadic-sparse}
	
	A \emph{dyadic grid} on $\R$ is a collection $\cD=\bigcup_{k\in\Z}\cD_k$ of intervals such that, for some $\ell>0$, each $\cD_k$ is a partition of $\R$ into intervals of length $2^{-k}\ell$, and every interval in $\cD_k$ is the union of two intervals in $\cD_{k+1}$. Two intervals in the same dyadic grid satisfy the nesting property: they are either disjoint or one contains the other. Furthermore, every
	interval has a unique dyadic parent which has twice its length. The maximal operator associated to $\cD$ is
	\begin{equation}
		M_{\cD}h(x)
		:=\sup_{\substack{Q\in\cD\\x\in Q}}
		\frac1{|Q|}\int_Q |h(y)|\dd y,
		\label{E:Max-Dyadic}
	\end{equation}
	where the supremum is taken over all the dyadic intervals in the grid $\cD$ containing $x$.	Dyadic differentiation gives $|h|\leq M_{\cD}h$ almost everywhere
	for $h\in L^1_{\mathrm{loc}}(\R)$; see Lerner and Nazarov \cite{LN19}*{Section~2.2}.
	
	We use the definition of $\eta$-sparse collections and the notation for sparse operators introduced in Subsection~\ref{SS:sparse}. A sparse family is called \emph{dyadic} if it is contained in a dyadic grid. Every sparse family is countable, since its associated sets $E_Q$ are pairwise disjoint and have positive
	measure. Moreover, every subcollection of an $\eta$-sparse collection is $\eta$-sparse, with the same sets $E_Q$. In particular, an infinite sparse family can be exhausted by finite subfamilies with the same sparseness	parameter. This fact is used in limiting arguments.	The disjointness of the sets $E_Q$ gives the Carleson packing estimate
	\begin{equation}
		\sum_{\substack{Q\in\cS\\Q\subseteq I}}|Q|
		\leq\eta^{-1}
		\sum_{\substack{Q\in\cS\\Q\subseteq I}}|E_Q|
		\leq\eta^{-1}|I|,
		\label{E:sparse-packing}
	\end{equation}
	for every bounded interval $I$.
	
	Finally, the three-lattice theorem \cite{LN19}*{Theorem~3.1} allows us to reduce estimates from general sparse operators to dyadic ones; see also \cite{DFPR25}*{Subsection~1.6}.	More precisely, given an $\eta$-sparse family $\cS$ and $1\leq r<\infty$, there exist three dyadic grids $\cD_j$ and $\eta'$-sparse families $\cS_j\subset\cD_j$, $j=1,2,3$, where
	$\eta'>0$ depends only on $\eta$, such that
	\begin{equation}
		T_{r,\cS}f\lesssim_{r,\eta}\sum_{j=1}^3T_{r,\cS_j}f,
		\qquad
		G_{r,\cS}f\lesssim_{r,\eta}\sum_{j=1}^3G_{r,\cS_j}f.
		\label{E:sparse-dyadic-reduction}
	\end{equation}
	These bounds hold almost everywhere. Because of \eqref{E:sparse-dyadic-reduction}, to prove Theorems~\ref{T:rough-endpoint} and~\ref{T:smooth-endpoint} for arbitrary $\eta$-sparse families $\cS$, it suffices to prove the bounds for $\eta$-sparse dyadic families $\cS\subset\cD$, with constants independent of the dyadic grid $\cD$. The proofs of Theorems~\ref{T:strong-rough} and~\ref{T:strong-smooth} do not need this reduction.

	\subsection{Elementary facts about Luxemburg norms}
	\label{SS:Ai-Luxemburg}
	
	Let $A$ be a Young function. Convexity and $A(0)=0$ give
	\begin{equation}
		A(\theta t)\leq\theta A(t),
		\qquad 0\leq\theta\leq1,
		\label{E:Ai-convex-scaling}
	\end{equation}
	since $\theta t=\theta t+(1-\theta)0$ is a convex combination. Thus, $A$ is strictly increasing: for $0<s<t$, $A(s)\leq(s/t) A(t)<A(t)$. In particular, $A^{-1}(1)$ is a well-defined positive number.
	
	The Luxemburg norm is monotone in $|g|$, which follows from its definition. It also satisfies the triangle inequality
	\begin{equation}
		\Norm{g+k}{A,Q}\leq\Norm{g}{A,Q}+\Norm{k}{A,Q}.
		\label{E:Triangle-Luxemburg}
	\end{equation}
	We will also need a comparison for nested intervals. If $I\subset J$, write
	$b=|J|/|I|$, and take $\lambda>\Norm{g}{A,J}$. Then, using \eqref{E:Ai-convex-scaling},
	\[
	\frac1{|I|}\int_IA\left(\frac{|g|}{b\lambda}\right)\dd x
	\leq\frac1{b|I|}\int_JA\left(\frac{|g|}{\lambda}\right)\dd x
	\leq\frac{|J|}{b|I|}=1.
	\]
	Taking the infimum over those $\lambda$ gives
	\begin{equation}
		\Norm{g}{A,I}\leq\frac{|J|}{|I|}\Norm{g}{A,J}.
		\label{E:Ai-enlargement}
	\end{equation}
	
	As a consequence of \eqref{E:Triangle-Luxemburg}, the Orlicz maximal function is subadditive:
	\begin{equation}
		M_A(g+k)\leq M_A g+M_A k.
		\label{E:Ai-subadd}
	\end{equation}
	Furthermore, we can compute the maximal function of a constant $c\geq0$ by
	\begin{equation}
		M_A c=\frac{c}{A^{-1}(1)}.
		\label{E:Ai-constant}
	\end{equation}
	Indeed, the condition for a constant function is exactly
	$A(c/\lambda)\leq1$, or $\lambda\geq c/A^{-1}(1)$. We will also use the Luxemburg norm of an indicator function. Let $E\subset\R$ be measurable and let $I$ be
	a bounded interval of positive length. If $|I\cap E|>0$, then
	\begin{equation}
		\|\indf{E}\|_{A,I}
		= \inf\left\{\lambda>0:	\frac{|I\cap E|}{|I|} A(1/\lambda)\leq1\right\}
		= \frac{1}{A^{-1}(|I|/|I\cap E|)}.
		\label{E:Ai-indicator-norm}
	\end{equation}
	If $|I\cap E|=0$, then $\|\indf{E}\|_{A,I}=0$. In particular, for $E=[0,1]$ and $y>1$, we obtain
	\begin{equation}
		M_A\indf{[0,1]}(y)
		= \frac{1}{A^{-1}(y)}.
		\label{E:opt-indicator-tail}
	\end{equation}
	since the interval $[0,y]$ attains the supremum in the definition of the maximal function. Finally, Jensen's inequality gives
	\begin{equation}
		\frac1{|I|}\int_I w\dd x
		\leq A^{-1}(1)\Norm{w}{A,I},
		\qquad Mw\leq A^{-1}(1)M_Aw.
		\label{E:transfer-average}
	\end{equation}
	Indeed, if $\lambda>0$ is admissible in the definition of the Luxemburg norm, then
	$A(|I|^{-1}\int_Iw/\lambda)\leq |I|^{-1}\int_IA(w/\lambda)\leq1$. Taking the infimum over such $\lambda$ gives \eqref{E:transfer-average}.

	\subsection{Maximal-function estimates}
	\label{SS:strong-maximal}
	
	Here we recall three maximal-function estimates that will be used in the proofs of Theorems~\ref{T:strong-rough} and~\ref{T:strong-smooth}. We begin with the classical Fefferman--Stein estimate, which goes back to
	\cite{FS71}.
	
	\begin{lemma}[The Fefferman--Stein estimate]
		\label{lem:fefferman-stein-maximal}
		For every $1<p<\infty$ and every weight $w$,
		\begin{equation}
			\int (Mf)^p w\dd x
			\lesssim_p \int |f|^p Mw\dd x.
			\label{E:Ai-FS}
		\end{equation}
	\end{lemma}
	
	The following lemma is part of a characterization of boundedness for Orlicz maximal operators $M_A$ by Pérez \cite{Perez94}*{Theorem 2.1}. In particular, we use the implication (i) $\implies$ (iv) with $u \equiv 1$ and $p'$ in place of $p$ in Pérez's theorem.
	
	\begin{lemma}
		\label{lem:perez-dual-maximal}
		Let $w$ be a weight, $1<p<\infty$ and $p'=p/(p-1)$. Suppose $A$ is a doubling Young function satisfying $\mathcal J_p(A)<\infty$. If $w>0$
		and $M_Aw$ is finite, then
		\begin{equation}
			\Norm{Mf}{L^{p'}((M_Aw)^{1-p'})}
			\lesssim_{p,A}\Norm{f}{L^{p'}(w^{1-p'})},
			\label{eq:perez-dual-maximal}
		\end{equation}
		where the implicit constant is independent of $w$ and $f$.
	\end{lemma}
	
	Finally, we need a variant of the classical result by Coifman and Rochberg \cite{CR80} regarding the function $(Mw)^{\delta}$ being an $A_1$ weight. Recall that a weight $w$ belongs to $A_1$ if $Mw\leq Kw$ almost everywhere for some $K<\infty$. The least such	$K$ is denoted by $[w]_{A_1}$. The Orlicz extension of the result in \cite{CR80} is already noted in \cite{Perez94}; see also \cite{Beltran18}*{Proposition~3.2}.
	
	\begin{lemma}
		\label{L:Ai-Aone}
		Let $A$ be a Young function and $w$ a weight satisfying	$0<M_Aw<\infty$. If $0<\delta<1$, then
		\begin{equation}
			M\left((M_Aw)^\delta\right)\lesssim_\delta (M_Aw)^\delta.
			\label{E:Ai-Aone}
		\end{equation}
		In particular, $(M_Aw)^\delta\in A_1$. 
	\end{lemma}
	
	Combining Lemmas~\ref{lem:fefferman-stein-maximal} and~\ref{L:Ai-Aone}, we get for
	$1\leq r<\rho<\infty$ and $0<\delta<1$,
	\begin{align}
		\Norm{M_rF}{L^\rho((M_Aw)^\delta)}^\rho
		&=\int \bigl(M(|F|^r)\bigr)^{\rho/r}(M_Aw)^\delta\dd x\notag\\
		&\lesssim_{\rho/r}\int |F|^\rho M((M_Aw)^\delta)\dd x
		\lesssim_{\rho/r,\delta}\int |F|^\rho (M_Aw)^\delta\dd x.
		\label{E:strong-Mr}
	\end{align}
	Here we recall $M_rF=(M(|F|^r))^{1/r}$, and the first inequality uses
	$\rho/r>1$.

	\section{Strong Fefferman--Stein-type estimates}
	\label{S:proof-strong}
	
	In this section we prove Theorems~\ref{T:strong-rough}
	and~\ref{T:strong-smooth} as consequences of a Fefferman--Stein type inequality for more general sparse operators $T_{r,\cS}$; see their definition in \eqref{E:sparse-operators}. Such estimates were proved by Beltran \cite{Beltran18}*{Theorem 4.1}, under the condition $1<r<\frac{p+1}{2}$. This gives the desired estimate in Theorem~\ref{T:strong-rough} for $p>3$ by taking $r=2$. In Proposition~\ref{P:strong-sparse} we extend Beltran's result to the range $1\le r <p$, which is sufficient to prove Theorems~\ref{T:strong-rough}
	and~\ref{T:strong-smooth}.
	
	We prove the general estimate for sparse operators $T_{r,\cS}$ in Subsection~\ref{SS:strong-sparse} and then apply it to prove the desired Theorems~\ref{T:strong-rough} and~\ref{T:strong-smooth} in Subsection~\ref{SS:strong-applications}. 
	
	\subsection{A Fefferman--Stein estimate for general sparse operators}
	\label{SS:strong-sparse}
	
	The proof of Proposition~\ref{P:strong-sparse} follows the same strategy as in \cite{Beltran18}*{Theorem 4.1}; see also \cite{DL14}. Beltran moves a fixed fractional power of the dual maximal function inside the sparse averages $\av{f}{r}{Q}$, which allows him to apply the classical Fefferman--Stein estimate with the $A_1$ weight $(M_Aw)^{1/2}$. A refinement of this approach lets us improve the boundedness range to $p>r$ by allowing any intermediate Hölder exponent $r<\rho<p$ (instead of the fixed $\rho=(p+1)/2$ in \cite{Beltran18}), and adjusting the remaining exponents accordingly, using the weight $(M_Aw)^\delta$ with $\delta=(\rho-1)/(p-1)$.
	
	\begin{proposition}
		\label{P:strong-sparse}
		Let $1\leq r<p<\infty$, $A$ be a doubling
		Young function and $\cS$ an $\eta$-sparse family with $0<\eta<1$. If $\mathcal J_p(A)<\infty$, then
		\begin{equation}
			\Norm{T_{r,\cS}f}{L^p(w)}
			\lesssim_{p,r,A,\eta}\Norm{f}{L^p(M_Aw)}
			\label{E:strong-sparse}
		\end{equation}
		for every weight $w$. The implicit constant is independent of $w$, $f$, and $\cS$.
	\end{proposition}
	
	\begin{proof}
		First we suppose that $\cS$ is finite, $f\in L^\infty_c(\R)$, and
		\begin{equation}
			0<\epsilon\leq w(x)\leq N<\infty,
			\label{E:Ai-regular-weight}
		\end{equation}
		and we remove these assumptions at the end of the proof. Denote $v=M_Aw$.
		By monotonicity and the value of the maximal function of a constant \eqref{E:Ai-constant},
		\[
		\frac{\epsilon}{A^{-1}(1)}\leq v(x)
		\leq\frac{N}{A^{-1}(1)}.
		\]
		Thus, all powers of the weights used below are finite and strictly
		positive. Since $T_{r,\cS}f=T_{r,\cS}(|f|)$, we can assume $f\geq0$.
		
		Choose any $\rho$ with $r<\rho<p$, and define
		\begin{equation}
			\rho':=\frac{\rho}{\rho-1},\qquad
			p':=\frac{p}{p-1},\qquad
			\delta:=\frac{\rho-1}{p-1},\qquad
			a:=\frac{p-\rho}{(p-1)\rho}.
			\label{E:Ai-parameters}
		\end{equation}
		Note that since $1\leq r<\rho<p$, we have $0<\delta<1$ and $0<a<1$.
		We need the following two identities in the first H\"older step:
		\begin{equation}
			(1-a)\rho'=p',\qquad
			-\frac{\delta\rho'}{\rho}=1-p'.
			\label{E:SR-first-Holder-exp}
		\end{equation}
		
		Now, let $h\geq0$ be bounded and compactly supported. Since
		$Mh\geq\av{h}{1}{Q}$ on $Q$, we have
		\[
		\av{f}{r}{Q}\av{h}{1}{Q}
		\leq\av{f(Mh)^a}{r}{Q}\av{h}{1}{Q}^{1-a}.
		\]
		Therefore,
		\begin{align}
			\int T_{r,\cS}f\,h\dd x
			&=\sum_{Q\in\cS}|Q|\av{f}{r}{Q}\av{h}{1}{Q}
			\leq\sum_{Q\in\cS}|Q|
			\av{f(Mh)^a}{r}{Q}\av{h}{1}{Q}^{1-a}\notag\\
			&\leq\frac1\eta\sum_{Q\in\cS}|E_Q|
			\av{f(Mh)^a}{r}{Q}\av{h}{1}{Q}^{1-a}
			\leq\frac1\eta\int M_r(f(Mh)^a)(Mh)^{1-a}\dd x,
			\label{E:Ai-sparse-pairing}
		\end{align}
		where we have used the sparseness of $\cS$ together with
		$M_r(f(Mh)^a)\geq\av{f(Mh)^a}{r}{Q}$ and
		$Mh\geq\av{h}{1}{Q}$ on $E_Q$. Next, we insert the factors $v^{\delta/\rho}$ and $v^{-\delta/\rho}$ in the last integral of \eqref{E:Ai-sparse-pairing} and apply H\"older's inequality with exponents $\rho,\rho'$ to obtain
		\begin{align*}
			\int M_r(f(Mh)^a)(Mh)^{1-a}\dd x
			&=\int\bigl[M_r(f(Mh)^a)v^{\delta/\rho}\bigr]
			\bigl[(Mh)^{1-a}v^{-\delta/\rho}\bigr]\dd x\\
			&\leq
			\Norm{M_r(f(Mh)^a)}{L^\rho(v^\delta)}
			\Norm{Mh}{L^{p'}(v^{1-p'})}^{1-a},
		\end{align*}
		where we used \eqref{E:SR-first-Holder-exp}. Thus, applying
		\eqref{E:strong-Mr} to the first factor, we get
		\begin{equation}
			\int T_{r,\cS}f\,h\dd x
			\lesssim_{r,\rho,\eta,\delta}
			\Norm{f(Mh)^a}{L^\rho(v^\delta)}
			\Norm{Mh}{L^{p'}(v^{1-p'})}^{1-a}.
			\label{E:Ai-after-first-Holder}
		\end{equation}
		Next, another application of H\"older's inequality with exponents $p/\rho$ and
		$p/(p-\rho)$ gives
		\begin{align*}
			\Norm{f(Mh)^a}{L^\rho(v^\delta)}^\rho
			&=\int(f^pv)^{\rho/p}
			(Mh)^{a\rho}v^{\delta-\rho/p}\dd x\\
			&\leq\left(\int f^pv\dd x\right)^{\rho/p}
			\left(\int(Mh)^{p'}v^{1-p'}\dd x\right)^{(p-\rho)/p}.
		\end{align*}
		Taking the $\rho$th root and using $p'(p-\rho)/(p\rho)=a$ gives
		\begin{equation}
			\Norm{f(Mh)^a}{L^\rho(v^\delta)}
			\leq\Norm{f}{L^p(v)}
			\Norm{Mh}{L^{p'}(v^{1-p'})}^{a}.
			\label{E:Ai-second-Holder}
		\end{equation}
		Substituting \eqref{E:Ai-second-Holder} into
		\eqref{E:Ai-after-first-Holder} gives
		\begin{align}
			\int T_{r,\cS}f\,h\dd x
			&\lesssim_{r,\rho,\eta,\delta}
			\Norm{f}{L^p(v)}\Norm{Mh}{L^{p'}(v^{1-p'})}
			\lesssim_{p,A}
			\Norm{f}{L^p(v)}\Norm{h}{L^{p'}(w^{1-p'})},
			\label{E:Ai-final-pairing}
		\end{align}
		where in the last line we have used
		Lemma~\ref{lem:perez-dual-maximal}.
		
		Finally, a standard duality argument shows
		\begin{equation}
			\Norm{T_{r,\cS}f}{L^p(w)}
			\leq C_{p,r,\rho,A,\eta,\delta}\Norm{f}{L^p(M_Aw)}.
			\label{E:Ai-finite-regular-bound}
		\end{equation}
		For a choice depending only on $p$ and $r$, one can take
		\[
		\rho=\frac{p+r}{2},\qquad
		\delta=\frac{p+r-2}{2(p-1)}.
		\]
		Thus the constant in \eqref{E:Ai-finite-regular-bound} depends
		only on $p,r,A,\eta$, and not on $\epsilon,N,f,w$, or $\cS$.
		
		To conclude the proof, we remove the initial assumptions. First, take the sequence
		\[
		w_n:=\min\{w,n\}+\frac1n,
		\]
		so that $1/n\leq w_n\leq n+1/n$ and $w_n\to w$. By subadditivity \eqref{E:Ai-subadd} and the maximal function of a constant \eqref{E:Ai-constant},
		\[
		M_Aw_n\leq M_A(\min\{w,n\})+\frac1{nA^{-1}(1)}
		\leq M_Aw+\frac1{nA^{-1}(1)},
		\]
		where in the last inequality we have used monotonicity. Thus, Fatou's lemma together with \eqref{E:Ai-finite-regular-bound} with $w_n$, which is uniform in $n$, shows the desired estimate for an arbitrary weight $w$.
		
		Next, we apply monotone convergence to the sparse family. Since every $\eta$-sparse family is countable, see Subsection~\ref{SS:dyadic-sparse}, we can enumerate $\cS=\{Q_1,Q_2,\ldots\}$ and put $\cS_m=\{Q_1,\ldots,Q_m\}$. Note that all these are $\eta$-sparse families with the same $E_Q$. Furthermore, since all coefficients are nonnegative, the sequence is non-decreasing and monotone convergence yields the desired estimate \eqref{E:Ai-finite-regular-bound} for $\cS$, since it is uniform in $m$. Finally, given a measurable $f$, we define the sequence $f_m=\min\{|f|,m\}\indf{[-m,m]}$. Another application of monotone convergence shows \eqref{E:Ai-finite-regular-bound} for $f$. This removes all initial restrictions and concludes the proof.
	\end{proof}
	
	\subsection{Applications to the $L^2$-average sparse operators}
	\label{SS:strong-applications}
	
	Now, we are ready to give the proofs of Theorems~\ref{T:strong-rough}
	and~\ref{T:strong-smooth} as consequences of Proposition~\ref{P:strong-sparse}. As explained in Section~\ref{sec:introduction}, by the pointwise sparse domination \eqref{E:sparse-domination}, it suffices to prove such estimates for the sparse operators $T_{2,\cS}$ and $G_{2,\cS}$, respectively. 
	
	\begin{proof}[Proof of Theorem~\ref{T:strong-rough}]
		Let $p>2$ and suppose that $\mathcal J_p(A)<\infty$.
		Proposition~\ref{P:strong-sparse} with $r=2$ gives
		\[
		\Norm{T_{2,\cS}f}{L^p(w)}
		\lesssim_{p,A,\eta}\Norm{f}{L^p(M_Aw)},
		\]
		proving the desired estimate \eqref{E:rough-strong-sparse}.
	\end{proof}
	
	\begin{proof}[Proof of Theorem~\ref{T:strong-smooth}]
		Let $p>2$, write $q=p/2>1$ and suppose that $\mathcal J_{q}(A)<\infty$. By \eqref{E:square-identity-Lp}, we can reduce to an estimate for $T_{1,\cS}$. Indeed, Proposition~\ref{P:strong-sparse} applies with $r=1$ and with $q$ in place of $p$, because its hypothesis is exactly
		$\mathcal J_q(A)=\mathcal J_{p/2}(A)<\infty$,
		\begin{align*}
			\Norm{G_{2,\cS}f}{L^p(w)}^2
			&=\Norm{T_{1,\cS}(|f|^2)}{L^q(w)}
			\lesssim_{q,A,\eta}\Norm{|f|^2}{L^q(M_Aw)}
			=\Norm{f}{L^p(M_Aw)}^2.
		\end{align*}
		Taking square roots proves the desired \eqref{E:smooth-strong-sparse}.
	\end{proof}

	\section{Endpoint weak Fefferman--Stein-type estimates}
	\label{S:proof-weak}
	
	In this section we prove Theorems~\ref{T:rough-endpoint} and~\ref{T:smooth-endpoint} in Subsections~\ref{SS:Transfer} and~\ref{SS:smooth-endpoint}, respectively. The two proofs use
	different strategies, but we recall that we have reduced to estimates for the sparse operators $T_{2,\cS}$ and $G_{2,\cS}$ in each theorem.
	
	Theorem~\ref{T:rough-endpoint} follows from a transfer argument that uses a strong-type Fefferman--Stein estimate for a fixed $s>2$ to show the corresponding weak-type endpoint estimate at $p=2$. The proof adapts the endpoint argument of Hyt\"onen and P\'erez \cite{HP15}*{Section~5} to \(L^2\)-average sparse operators. The idea is to perform a dyadic Calderón--Zygmund decomposition of \(|f|^2\) at level $\lambda^2$, which produces a good part that preserves the relevant averages outside the bad set. Localization of the Orlicz maximal function of the truncated weight then controls the weighted cost of this replacement. This use of the decomposition and dyadic nesting also appears in the more general sparse setting of Frey and Nieraeth \cite{FN19}*{Section~2}.
	
	For the smooth analogue in Theorem~\ref{T:smooth-endpoint}, we use \eqref{E:square-identity} to reduce to a weak $L^1$-estimate for the sparse operator $T_{1,\cS}$ and use the Fefferman--Stein-type estimate for this operator proved by Domingo-Salazar, Lacey, and Rey in \cite{DLR16}. In their approach they directly analyze the endpoint distribution function, which leads to the refined condition $\mathcal C_A<\infty$.

	\subsection{A transfer argument from strong-type to endpoint weak-type estimates}
	\label{SS:Transfer}
	
	Before stating the transfer result, we need the following localization
	estimate for Orlicz maximal functions; see
	\cite{HP15}*{(36)}. This will be used to control the weighted
	contribution of the good part on the bad intervals in the transfer argument. Below $3P$ denotes the concentric triple of the interval $P$.
	
	\begin{lemma}
		\label{L:transfer-localization}
		Let $A$ be a Young function, $P$ a bounded interval of positive
		length, and $u,w$ weights with $0\leq u\leq w$ and $u=0$
		almost everywhere on $3P$. Then
		\begin{equation}
			M_Au(x)\lesssim\inf_{y\in P}M_Aw(y),\qquad x\in P.
			\label{E:transfer-localization}
		\end{equation}
	\end{lemma}
	
	\begin{proof}
		Fix $x,y\in P$ and an interval $I\ni x$. We can assume that $\Norm{u}{A,I}>0$, for otherwise the estimate is trivial, and thus $I$ intersects the complement of $3P$ on a set on which $u$ is nonzero. Since $x\in P$, we have $|I|\geq|P|$. Let $J$ be the smallest interval containing $I\cup P$, so $|J|\leq|I|+|P|\leq2|I|$, and $y\in J$. By the comparison between nested intervals \eqref{E:Ai-enlargement} and monotonicity,
		\[
		\Norm{u}{A,I}
		\leq2\Norm{u}{A,J}
		\leq2\Norm{w}{A,J}
		\leq2M_Aw(y).
		\]
		Taking the supremum over $I\ni x$ shows the desired estimate.
	\end{proof}
	
	Now we are ready to state the transfer principle.
	
	\begin{proposition}
		\label{P:transfer-principle}
		Fix $s>2$, a Young function $A$, and $0<\eta<1$. Suppose that there exists some $K>0$ such that
		\begin{equation}
			\int (T_{2,\cS}h)^s u\dd x
			\leq K\int |h|^s M_Au\dd x,
			\label{E:transfer-strong-input}
		\end{equation}
		for every finite \(\eta\)-sparse dyadic family \(\cS\),
		every \(h\in L_c^\infty(\R)\), and every weight \(u\). Then,
		\begin{equation}
			\lambda^2w\{T_{2,\cS}f>\lambda\}
			\lesssim_{s,A,K}
			\int |f|^2M_Aw\dd x,
			\label{E:transfer-weak-output}
		\end{equation}
		for every \(\eta\)-sparse dyadic family
		\(\cS\), every weight \(w\), every measurable \(f\), and
		every \(\lambda>0\).
	\end{proposition}
	
	\begin{proof}
		First, we assume that $\cS\subset\cD$ is finite and $f\in L_c^\infty(\R)$ and we will remove these assumptions at the end of the proof. Write $v=M_Aw$, fix $\lambda>0$, and let $M_{\cD}$ be the dyadic maximal operator as defined in \eqref{E:Max-Dyadic}. Let $\{P_j\}_j$ be the maximal dyadic intervals for which
		\begin{equation}
			\frac1{|P_j|}\int_{P_j}|f|^2\dd x>\lambda^2,
			\label{E:transfer-bad-intervals}
		\end{equation}
		and denote their union by $B=\{M_{\cD}(|f|^2)>\lambda^2\}$. Note that by maximality
		\begin{equation}
			\lambda^2<\frac1{|P_j|}\int_{P_j}|f|^2\dd x\leq2\lambda^2,
			\label{E:transfer-bad-upper}
		\end{equation}
		and dyadic differentiation gives $|f|^2\leq\lambda^2$ almost everywhere on $B^c$. Now, define
		\begin{equation}
			g=|f|^2\indf{B^c}
			+\sum_j\left(\frac1{|P_j|}\int_{P_j}|f|^2\dd x\right)\indf{P_j}.
			\label{E:transfer-good-energy}
		\end{equation}
		Then, \(0\leq g\leq2\lambda^2\), \(\int_{P_j}g\dd x=\int_{P_j}|f|^2\dd x\), and \(\sqrt g\in L_c^\infty(\R)\).
		
		Now, fix $x\notin B$ and $Q\in\cD$ containing $x$. If $P_j \cap Q \neq \emptyset$, by dyadic nesting $P_j\subseteq Q$ or $Q\subseteq P_j$, but the latter is impossible since $x\notin B$. Thus, the maximal intervals are disjoint from $Q$ or contained in $Q$. Therefore, 
		\begin{equation}
			\int_Qg\dd x=\int_Q|f|^2\dd x,
			\qquad
			\av{\sqrt g}{2}{Q}=\av{f}{2}{Q}.
			\label{E:transfer-preserved-averages}
		\end{equation}
		Hence
		\begin{equation}
			T_{2,\cS}f(x)=T_{2,\cS}(\sqrt g)(x),
			\qquad\text{for almost every }x\notin B.
			\label{E:transfer-preserved-operator}
		\end{equation}
		
		Next, denote $B^*=\bigcup_j3P_j$. Since every $y\in P_j$ belongs to $3P_j$,
		\[
		w(3P_j)\leq3|P_j|\inf_{y\in P_j}Mw(y)
		\leq3\lambda^{-2}\int_{P_j}|f|^2\,Mw\dd x,
		\]
		where in the second inequality we have used
		\eqref{E:transfer-bad-intervals}. Thus, using the disjointness of $P_j$
		\begin{equation}
			w(B^*)\leq3\lambda^{-2}\int |f|^2\,Mw\dd x
			\leq3A^{-1}(1)\lambda^{-2}\int |f|^2v\dd x,
			\label{E:transfer-bad-weight}
		\end{equation}
		where in the second inequality we have used \eqref{E:transfer-average}.
		
		Now, define $u=w\indf{(B^*)^c}$ and denote $v_0=M_Au$. Note that $0\le u \le w$ and $u=0$ on $3P_j$, so we can apply Lemma~\ref{L:transfer-localization} to get
		\[
		\sup_{x\in P_j}v_0(x)\lesssim\inf_{y\in P_j}v(y).
		\]
		Furthermore, using that $g$ is constant on $P_j$,
		\begin{align*}
			\int_{P_j}g v_0\dd x
			& = \left(\frac1{|P_j|}\int_{P_j}|f|^2\dd x\right)
			\int_{P_j}v_0\dd x
			\lesssim \left(\int_{P_j}|f|^2\dd x\right)\inf_{P_j}v
			\leq \int_{P_j}|f|^2v\dd x.
		\end{align*}
		Hence, adding the integrals on $B^c$ and the disjoint $P_j$ we get
		\begin{equation}
			\int g M_Au\dd x\lesssim\int |f|^2 M_Aw\dd x=\int |f|^2v\dd x.
			\label{E:transfer-good-weight}
		\end{equation}
		Finally, using Chebyshev's inequality together with \eqref{E:transfer-preserved-operator},
		\begin{align*}
			w\bigl(\{T_{2,\cS}f>\lambda\}\setminus B^*\bigr)
			&\leq\lambda^{-s}\int \bigl(T_{2,\cS}(\sqrt g)\bigr)^s u\dd x
			\leq K\lambda^{-s}\int g^{s/2}M_Au\dd x\\
			&\leq K\lambda^{-s}(2\lambda^2)^{s/2-1}
			\int g M_Au\dd x
			\lesssim_s K\lambda^{-2}\int |f|^2v\dd x,
		\end{align*}
		where in the second inequality we have used the hypothesis \eqref{E:transfer-strong-input}; in the third one $s>2$ and $g\leq2\lambda^2$; and in the fourth one \eqref{E:transfer-good-weight}. Adding
		\eqref{E:transfer-bad-weight} proves the desired estimate
		\eqref{E:transfer-weak-output}.
		
		To finish the proof we use a limiting argument to remove the assumptions $\cS$ finite and $f\in L_c^\infty(\R)$. As in the proof of Proposition~\ref{P:strong-sparse} we can take finite families \(\cS_m\) and \(f_m=\min\{|f|,m\}\indf{[-m,m]}\) so that $T_{2,\cS_m} f_m$ increases pointwise to $T_{2,\cS}f$. Thus, we can apply monotone convergence to the integral on the right hand side and continuity from below for the weighted measures on the left hand side to get the general estimate.
	\end{proof}
	
	\begin{proof}[Proof of Theorem~\ref{T:rough-endpoint}]
		Take \(A\) a doubling Young function satisfying
		\(\mathcal J_s(A)<\infty\) for some \(s>2\). Theorem~\ref{T:strong-rough}, applied with \(p=s\), gives \eqref{E:transfer-strong-input} with a constant
		depending only on \(s\), \(A\), and \(\eta\). Thus, applying Proposition~\ref{P:transfer-principle} we get the desired estimate \eqref{E:transfer-rough-general}.
	\end{proof}
	
	\begin{remark}
		The same argument in the transfer principle of Proposition~\ref{P:transfer-principle} is valid for the operators \(T_{r,\cS}\) and \(G_{r,\cS}\), \(1\leq r<\infty\). Thus, a strong-type estimate at one fixed exponent \(s>r\) implies a weak-type estimate at \(p=r\), with the same
		Orlicz bump. In this case, one has to use a dyadic decomposition of \(|f|^r\) at height \(\lambda^r\).
		
		Therefore, for \(G_{2,\cS}\), Theorem~\ref{T:strong-smooth} gives a weak \(L^2\) estimate whenever \(A\) is doubling and \(\mathcal J_{s/2}(A)<\infty\) for some \(s>2\). However, \eqref{E:square-identity} allows the direct endpoint argument of Domingo-Salazar, Lacey, and Rey \cite{DLR16}, used in the next subsection, to get Fefferman--Stein estimates with smaller Orlicz bumps.
	\end{remark}

	\subsection{Proof of Theorem~\ref{T:smooth-endpoint}}
	\label{SS:smooth-endpoint}
	
	The proof of Theorem~\ref{T:smooth-endpoint} is a consequence of a weak $L^1$ Fefferman--Stein-type inequality for $T_{1,\cS}$ proved by Domingo-Salazar, Lacey, and Rey in \cite{DLR16}*{Section~3}. Recall the convergence condition $\mathcal C_A<\infty$ defined in \eqref{E:endpoint-bump} and used in the statement of Theorem~\ref{T:smooth-endpoint}.
	
	\begin{proposition}
		\label{P:C-weak-one}
		Let $A$ be as in Theorem~\ref{T:smooth-endpoint}, with
		$\mathcal C_A<\infty$. For every $\eta$-sparse dyadic family
		$\cS$, every weight $w$, and every nonnegative measurable
		function $F$,
		\begin{equation}
			\Norm{T_{1,\cS}F}{L^{1,\infty}(w)}
			\lesssim_\eta
			\mathcal C_A\int_{\R}F(x)M_A w(x)\dd x.
			\label{E:C-weak-one}
		\end{equation}
	\end{proposition}
	
	\begin{remark}
		The authors in \cite{DLR16} state \eqref{E:C-weak-one} for Calderón--Zygmund operators in their Theorem~1.6, but they reduce to the sparse operator $T_{1,\cS} $ in their Section 2 and prove \eqref{E:C-weak-one} for the sparse operator in their Section 3.
		
		Furthermore, they use the stronger sparse condition:
		\begin{equation}
			\left|\bigcup_{\substack{R\in\cS , \, R\subsetneq Q}}R\right|
			\leq \frac{|Q|}{8},
			\qquad Q\in\cS.
			\label{E:strong-sparse-def}
		\end{equation}
		However, we can reduce to this condition from our $\eta$-sparse family $\cS$. Indeed, by the Carleson packing estimate \eqref{E:sparse-packing}, every $\eta$-sparse dyadic family $\cS$ satisfies a Carleson condition with constant $\eta^{-1}$. Hence, by \cite{LN19}*{Lemma 6.6}, we can partition $\cS$ into at most $\lceil8/\eta\rceil$ subfamilies $\cS_j$, each satisfying \eqref{E:strong-sparse-def}. Applying the weak $L^1$ estimate of \cite{DLR16} to each subfamily and using the quasi-triangle inequality in $L^{1,\infty}(w)$, we obtain \eqref{E:C-weak-one} for the original family $\cS$, with an additional constant depending only on $\eta$.
	\end{remark}
	
	\begin{proof}[Proof of Theorem~\ref{T:smooth-endpoint}]
		The proof is now a consequence of Proposition~\ref{P:C-weak-one}. Indeed, using \eqref{E:C-weak-one}, together with \eqref{E:square-identity}, one gets
		\begin{align*}
			\Norm{G_{2,\cS}f}{L^{2,\infty}(w)}^2
			&=\Norm{T_{1,\cS}(|f|^2)}{L^{1,\infty}(w)}
			\lesssim_\eta
			\mathcal C_A\Norm{f}{L^2(M_A w)}^2.
		\end{align*}
		Taking square roots proves the desired estimate
		\eqref{E:smooth-endpoint-sparse}. By the sparse domination \eqref{E:sparse-domination}, this implies the desired Fefferman--Stein estimate for the smooth Rubio de Francia square function $G^{\Omega}$.
	\end{proof}

	\section{Optimality of the estimates}
	\label{S:optimality}
	
	In this section, we discuss the optimality of the integrability conditions in our Fefferman--Stein estimates. That is, we study whether the estimates are sharp in terms of the growth of the Young function $A$. First, in Subsection~\ref{SS:Optimal-RdF}, we show some necessity conditions for the Rubio de Francia square function $T^{\Omega}$ and deduce the failure of its strong endpoint estimate from the thin-set concentration theorem of \cite{SS26}. Next, in Subsection~\ref{SS:Optimal-sparse}, we study the case of the sparse operators.
	
	Throughout this section we will assume that the operators satisfy uniform Fefferman--Stein estimates and derive the necessary condition on the growth of $A$	in each case. By a uniform estimate we mean that the constants in the estimates are independent of the weight, the input function, and the frequency collection $\Omega$ or sparse family $\cS$. More precisely, for a sparse operator, a uniform estimate means that the bound holds for all finite $\eta$-sparse dyadic families $\cS$ with a constant depending only on $p$, $A$, and $\eta$. 
	
	Before focusing on the operators, we explain the construction that we will use to test the Fefferman--Stein estimates, both for the Rubio de Francia
	square function and the sparse operators.
	
	\begin{lemma}
		\label{L:necessity-test}
		Let $A$ be a Young function, $1<p<\infty$, and take
		$w_0=\indf{[0,1]}$. For $R>2$, define
		\begin{equation}
				F_{p,R}(y)
				:=
				\left(\frac{A^{-1}(y)}{y}\right)^{\frac{1}{p-1}}
				\indf{[2,R]}(y), \qquad
				K_{p,R}
				:=
				\int_2^R
				\left(\frac{A^{-1}(y)}{y}\right)^{\frac{1}{p-1}}
				\frac{\dd y}{y}.
			\label{E:necessity-test-functions}
		\end{equation}
		Then, $F_{p,R} \in L^\infty_c(\R)$, $F_{p,R} \ge 0$, and
		\begin{equation}
			\int_{\R} F_{p,R}(y)^p M_Aw_0(y)\dd y
			=
			K_{p,R}
			=
			\int_2^R \frac{F_{p,R}(y)}{y}\dd y.
			\label{E:necessity-test-identities}
		\end{equation}
		Moreover,
		\begin{equation}
			\sup_{R>2} K_{p,R}<\infty
			\quad\Longleftrightarrow\quad
			\mathcal J_p(A)<\infty.
			\label{E:necessity-test-condition}
		\end{equation}
	\end{lemma}
	
	\begin{proof}
		First, we use the maximal function of the indicator function of $[0,1]$ calculated in \eqref{E:opt-indicator-tail}, which gives $M_Aw_0(y)=1/A^{-1}(y)$ for $y>1$. Hence,
		\[
		F_{p,R}(y)^p M_Aw_0(y)
		=
		\frac{F_{p,R}(y)}{y},
		\qquad 2\leq y\leq R.
		\]
		This shows \eqref{E:necessity-test-identities}. To prove \eqref{E:necessity-test-condition}, we use $A^{-1}(y)^r=r\int_0^{A^{-1}(y)}t^{r-1}\dd t$ together with Tonelli's theorem, to get
		\begin{equation}
			\int_2^\infty\left(\frac{A^{-1}(y)}y\right)^r\frac{\dd y}y
			=\frac{A^{-1}(2)^r}{r2^r}
			+\int_{A^{-1}(2)}^\infty\left(\frac t{A(t)}\right)^r\frac{\dd t}t,
			\qquad r>0.
			\label{E:opt-inverse-integral}
		\end{equation}
		In particular, taking $r=1/(p-1)$, the integral on the left hand side is finite if and only if $\mathcal J_p(A)<\infty$. Finally, by monotone convergence, the left-hand side is $\lim_{R\to\infty}K_{p,R}$, which shows \eqref{E:necessity-test-condition}.
	\end{proof}

	\subsection{Optimality for the Rubio de Francia square function}
	\label{SS:Optimal-RdF}
	
	First, we recall the necessity of $\mathcal J_q(A)<\infty$ for strong-type Fefferman--Stein estimates for the Hilbert transform; see P\'erez \cite{Perez94} and the discussion following Theorem~1.3 in \cite{Beltran18}. In the proposition below, we adapt that counterexample to derive a necessary condition for weak-type estimates for $T^{\Omega}$, which is also necessary for the corresponding strong-type estimates.
	
	\begin{proposition}
		\label{P:opt-necessary-RdF}
		Let $A$ be a Young function and $2\le p<\infty$. Suppose that the following uniform estimate holds:
		\begin{equation}
			\Norm{T^\Omega f}{L^{p,\infty}(w)}
			\lesssim\Norm{f}{L^p(M_Aw)}.
			\label{E:opt-necessary-RdF-hypo}
		\end{equation}
		Then, $\mathcal J_p(A)<\infty$. 
	\end{proposition}
	
	\begin{proof}
		We test \eqref{E:opt-necessary-RdF-hypo} with $w_0 = \indf{[0,1]}$ and $\Omega$ consisting of one bounded interval, using the function $F_{p,R}$ and constant $K_{p,R}$ defined in \eqref{E:necessity-test-functions} in Lemma~\ref{L:necessity-test}. Indeed, by Lemma~\ref{L:necessity-test}, to prove the proposition, it suffices to show that $K_{p,R} \lesssim 1$ for every $R>2$, with the constant independent of $R$.
		
		Furthermore, the first equality in \eqref{E:necessity-test-identities} shows $\|F_{p,R}\|_{L^p(M_Aw_0)}=K_{p,R}^{1/p}$ on the right hand side of the hypothesis \eqref{E:opt-necessary-RdF-hypo}. To estimate the left hand side, take the frequency interval $\omega=(0,L)$ for some $L>0$. Then, for every $x\in[0,1]$, Fubini's theorem gives
		\begin{equation}
			P_{(0,L)}F_{p,R}(x)
			=\frac1{2\pi i}\int_2^R
			\frac{F_{p,R}(y)}{x-y}e^{2\pi iL(x-y)}\dd y-\frac1{2\pi i}\int_2^R
			\frac{F_{p,R}(y)}{x-y}\dd y
			\longrightarrow\frac i2HF_{p,R}(x),
			\label{E:opt-Hilb-point}
		\end{equation}
		as $L \to \infty$, where $H$ denotes the Hilbert transform. For the limit, we have used the Riemann--Lebesgue lemma, since $x\in[0,1]$ and $F_{p,R}$ is supported on $[2,R]$. Furthermore, using that $F_{p,R}\geq 0$ and $x\in [0,1]$, we can estimate the Hilbert transform by
		\begin{equation}
			\Abs{HF_{p,R}(x)}
			=\frac{1}{\pi}\int_2^R \frac{F_{p,R}(y)}{y-x}\dd y
			\geq \frac{1}{\pi}\int_2^R \frac{F_{p,R}(y)}{y}\dd y
			=\frac{K_{p,R}}{\pi}.
			\label{E:opt-Hilb-low}
		\end{equation}
		Then, for each $R>2$, take
		\[
		E_L:=\left\{x\in[0,1]:
		\Abs{P_{(0,L)}F_{p,R}(x)}>\frac{K_{p,R}}{4\pi}\right\}.
		\]
		The pointwise convergence \eqref{E:opt-Hilb-point} and \eqref{E:opt-Hilb-low} imply that $\indf{E_L}(x)\to1$ for every $x\in[0,1]$. Thus, we can choose a finite $L_R>0$ such that $|E_{L_R}|\ge1/2$.	Since $T^{\{(0,L_R)\}}F_{p,R}=\Abs{P_{(0,L_R)}F_{p,R}}$, we have
		\[
		\Norm{T^{\{(0,L_R)\}}F_{p,R}}{L^{p,\infty}(w_0)}
		\ge \frac{K_{p,R}}{4\pi}|E_{L_R}|^{1/p}
		\ge \frac{K_{p,R}}{4\pi\,2^{1/p}}.
		\]
		Combining this lower bound with the hypothesis \eqref{E:opt-necessary-RdF-hypo} and the identities \eqref{E:necessity-test-identities} gives $K_{p,R}\lesssim K_{p,R}^{1/p}$, with the implicit constant independent of $R$. Thus, $K_{p,R} \lesssim 1$ and applying Lemma~\ref{L:necessity-test} shows $\mathcal J_p(A)<\infty$. 
	\end{proof}

	The above Proposition~\ref{P:opt-necessary-RdF} shows the optimality with respect to the growth of the Young function $A$ in Theorem~\ref{T:strong-rough}. Regarding the weak endpoint, Theorem~\ref{T:rough-endpoint} proves sufficiency with $\mathcal J_s(A)<\infty$, for some $s>2$, and Proposition~\ref{P:opt-necessary-RdF} shows the necessity of $\mathcal J_2(A)<\infty$. Whether the latter is sufficient remains open. A concrete example of such a Young function is $A(t)\simeq t\log t\,(\log\log t)^{1+\varepsilon}$ as $t\to\infty$, $\varepsilon>0$, which satisfies $\mathcal J_2(A)<\infty$ but $\mathcal J_s(A)=\infty$ for every $s>2$.
	
	Shakhmurov and Shahmurov \cite{SS26}*{Corollary~8.2} rule out strong endpoint estimates with power maximal operators $M_r$, $1\leq r<\infty$, and finite iterates of $M$. Their thin-set concentration theorem \cite{SS26}*{Theorem~1.2} yields the following extension to arbitrary Orlicz maximal operators.
	
	\begin{proposition}
		\label{P:opt-no-strong-endpoint-RdF}
		For every Young function $A$, the estimate 
		\begin{equation}
			\Norm{T^\Omega f}{L^2(w)}
			\lesssim_A \Norm{f}{L^2(M_Aw)},
			\label{E:opt-no-strong-endpoint-RdF-hypo}
		\end{equation}
		does not hold uniformly over all weights $w$ and all finite	collections $\Omega$ of pairwise disjoint intervals.
	\end{proposition}
	
	\begin{proof}
		Fix $0<\kappa<1$. By \cite{SS26}*{Theorem~1.2},
		for every $0<\delta<1$ there are bounded measurable
		sets $E,F\subset\R$, a nonzero $f\in C_c^\infty(\R)$
		with $\supp f\subset F$, and a finite collection
		$\Omega$ of pairwise disjoint intervals such that
		\[
		M\indf{E}\leq\delta\quad\text{on }F,
		\qquad
		\int_E (T^\Omega f)^2\dd x
		>\kappa\Norm{f}{L^2}^2.
		\]
		Combining the first estimate above with \eqref{E:Ai-indicator-norm}, we get for $x\in F$,
		\[
		M_A\indf{E}(x)
		\leq\frac{1}{A^{-1}(1/\delta)}.
		\]
		Suppose that \eqref{E:opt-no-strong-endpoint-RdF-hypo} holds for $T^\Omega$ with a constant $C_A$ independent of the weight and of $\Omega$. Applying it with
		$w=\indf{E}$ and using $\supp f\subset F$,
		\[
		\begin{aligned}
			\kappa\Norm{f}{L^2}^2
			<\int_E (T^\Omega f)^2\dd x
			\leq C_A^2 \int_{\R}|f|^2M_A\indf{E}\dd x
			\leq \frac{C_A^2}{A^{-1}(1/\delta)} \Norm{f}{L^2}^2.
		\end{aligned}
		\]
		Since $f\neq0$, this implies
		\[
		\kappa<
		\frac{C_A^2}{A^{-1}(1/\delta)},
		\]
		which is impossible as $\delta\to 0$.
	\end{proof}

	\subsection{Optimality for sparse operators}
	\label{SS:Optimal-sparse}
	
	Now, we focus on the optimality for the sparse operators $T_{2,\cS}$ and $G_{2,\cS}$. We remark that \eqref{E:sparse-domination} gives pointwise boundedness of the Rubio de Francia operators by these sparse ones, so the necessity condition of Proposition~\ref{P:opt-necessary-RdF} is automatically transferred to $T_{2,\cS}$. However, we are able to prove stronger lower estimates for the sparse operators.
	
	First, we show necessity for the weak Fefferman--Stein type estimates for $p>2$. We focus on the operator $G_{2,\cS}$; a similar argument is valid for $T_{2,\cS}$, which would give the optimal $\mathcal J_{p}(A)<\infty$ necessary condition we also get by Proposition~\ref{P:opt-necessary-RdF}.
	
	\begin{proposition}
		\label{P:opt-necessary-sparse}
		Let $A$ be a Young function and $2< p<\infty$. Suppose that the following uniform estimate holds:
		\begin{equation}
			\Norm{G_{2,\cS} f}{L^{p,\infty}(w)}
			\lesssim\Norm{f}{L^p(M_Aw)}.
			\label{E:opt-necessary-sparse-hypo}
		\end{equation}
		Then $\mathcal J_{p/2}(A)<\infty$. 
	\end{proposition}
	
	\begin{proof}
		Again we test \eqref{E:opt-necessary-sparse-hypo} with $w_0=\indf{[0,1]}$ and for the function $F_{p/2,R}^{1/2}$, where $F_{p,R}$ is from \eqref{E:necessity-test-functions} in Lemma~\ref{L:necessity-test}. Let $0<\eta<1$, choose $b=2^m$ with $1-b^{-1}\geq\eta$ and define the sequence
		\begin{equation}
			Q_j=[0,b^j),\qquad
			\cS_N=\{Q_0,\ldots,Q_N\}.
			\label{E:opt-chain}
		\end{equation}
		Note that $\cS_N$ is $\eta$-sparse, by choosing $E_{Q_0}=Q_0$ and $E_{Q_j} = Q_j\setminus Q_{j-1}$ for $j=1,\ldots,N$. Now, we take $R=b^N$ and $q=p/2$. Using that $F_{q,R} \geq0$ and that it is supported in $[2,R]$, we get for $x\in[0,1)$,
		\begin{equation}
			\begin{split}
				T_{1,\cS_N}F_{q,R}(x)
				&=\sum_{j=0}^N b^{-j} \int_0^{b^j} F_{q,R}(y) \dd y
				=\int_2^{R}F_{q,R}(y)\sum_{\substack{0\leq j\leq N\\b^j>y}}b^{-j}\dd y \\
				& \geq\frac1b\int_2^{R}\frac{F_{q,R}(y)}y\dd y
				=\frac{K_{q,R}}{b}.
				\label{E:opt-sparse-Hardy}
			\end{split}
		\end{equation}
		Thus, by \eqref{E:square-identity}, we have
		\begin{equation}
			G_{2,\cS_N}\left(F_{q,R}^{1/2}\right)(x)
			=\left(T_{1,\cS_N}F_{q,R}\right)^{1/2} 
			\geq \left(\frac{K_{q,R}}{b}\right)^{1/2},
			\qquad x\in[0,1).
		\end{equation} 
		This implies for the left hand side of our assumption \eqref{E:opt-necessary-sparse-hypo} 
		\[
			\Norm{G_{2,\cS_N}\left(F_{q,R}^{1/2}\right)}{L^{p,\infty}(w_0)}
			\geq \left(\frac{K_{q,R}}{b}\right)^{1/2}.
		\]
		For the right hand side, we have
		\begin{equation}
			\Norm{F_{q,R}^{1/2}}{L^p(M_Aw_0)}
			= \left(\int_2^R \left(\frac{A^{-1}(y)}{y}\right)^{\frac{1}{q-1}}
			\frac{\dd y}{y}\right)^{1/p}
			=K_{q,R}^{1/p}.
		\end{equation}
		Thus, the assumption \eqref{E:opt-necessary-sparse-hypo} implies $K_{q,R}^{1/2-1/p}\lesssim 1$ for every $R>2$, with constant independent of $R$. Since $R=b^N \to \infty$ as $N\to\infty$, Lemma~\ref{L:necessity-test} gives the desired $\mathcal J_{p/2}(A)<\infty$.
	\end{proof}
	
	Propositions~\ref{P:opt-necessary-RdF} and~\ref{P:opt-necessary-sparse} show that estimates for $T_{2,\cS}$ and $G_{2,\cS}$ from Theorems~\ref{T:strong-rough} and~\ref{T:strong-smooth}, respectively, are optimal with respect to the growth of the Young function $A$. Furthermore, as in the case of $T^{\Omega}$, the optimality at the weak endpoint $p=2$ for $T_{2,\cS}$ remains open, since Proposition~\ref{P:opt-necessary-RdF} shows the necessity of $\mathcal J_2(A)<\infty$ and Theorem~\ref{T:rough-endpoint} proves sufficiency with $\mathcal J_s(A)<\infty$, for a fixed $s>2$.
	
	For the sparse operators, strong endpoint failure already occurs in unweighted $L^2(\R)$, as the next proposition shows. This differs from the Fourier square functions, which are bounded on unweighted $L^2$, despite the weighted
	endpoint obstruction in	Proposition~\ref{P:opt-no-strong-endpoint-RdF}.
	
	\begin{proposition}
		\label{P:opt-no-strong-endpoint}
		For every Young function $A$ and every fixed $0<\eta<1$, neither of the estimates
		\[
		\Norm{T_{2,\cS}f}{L^2(w)}\lesssim\Norm{f}{L^2(M_Aw)},
		\qquad
		\Norm{G_{2,\cS}f}{L^2(w)}\lesssim\Norm{f}{L^2(M_Aw)}
		\]
		holds uniformly over finite $\eta$-sparse dyadic families, even for $w=1$.
	\end{proposition}
	
	\begin{proof}
		We use the sparse family \eqref{E:opt-chain} and $f=\indf{[0,1)}$. Then, by the calculation of the maximal function of a constant \eqref{E:Ai-constant},
		\[
		\Norm{f}{L^2(M_A1)}^2=\frac1{A^{-1}(1)}.
		\]
		Furthermore,
		\[
		G_{2,\cS_N}f(x)^2=\sum_{j=0}^Nb^{-j}\indf{Q_j}(x),\qquad
		\Norm{G_{2,\cS_N}f}{L^2}^2
		=\sum_{j=0}^Nb^{-j}|Q_j|=N+1.
		\]
		Letting $N\to\infty$ and using $T_{2,\cS_N}f\geq G_{2,\cS_N}f$, we see that the strong $L^2$-estimates are impossible.
	\end{proof}
	
	Finally, we show a weak endpoint obstruction for the smooth sparse operator $G_{2,\cS}$. In this case, we use the counterexample for the Hilbert transform of Caldarelli, Lerner, and Ombrosi	\cite{CLO17}*{Theorem~1.1}, which strengthens the failure with $Mw$ proved by Reguera and Thiele \cite{RT12}. 
	
	\begin{proposition}
		\label{P:opt-smooth-subcritical}
		If a Young function $A$ satisfies
		\begin{equation}
			\lim_{t\to\infty}\frac{A(t)}{t\log\log(e^e+t)}=0,
			\label{E:opt-subcritical}
		\end{equation}
		then the uniform estimate
		\begin{equation}
			\Norm{G_{2,\cS}f}{L^{2,\infty}(w)}
			\lesssim\Norm{f}{L^2(M_A w)}
			\label{E:opt-weak-smooth-endpoint}
		\end{equation}
		does not hold. In particular, the estimate with $Mw$ is false.
	\end{proposition}
	
	\begin{proof}
		By contradiction, assume that \eqref{E:opt-weak-smooth-endpoint} holds. Let $g\in L^\infty_c(\R)$ and set $F=|g|$. By \eqref{E:square-identity-Lp}, we have
		\begin{equation}
			\Norm{G_{2,\cS}\left(F^{1/2}\right)}{L^{2,\infty}(w)}^2
			=\Norm{T_{1,\cS}F}{L^{1,\infty}(w)},
			\label{E:opt-square-weak}
		\end{equation}
		so \eqref{E:opt-weak-smooth-endpoint} would imply
		$\Norm{T_{1,\cS}F}{L^{1,\infty}(w)}
		\lesssim\int F M_A w\dd x$.
		The pointwise sparse domination of the Hilbert transform gives
		$|Hg|\lesssim\sum_{j=1}^3T_{1,\cS_j}(|g|)$; see \cite{Lerner16}*{Theorem 3.1}. Hence, we get
		\[
		\Norm{Hg}{L^{1,\infty}(w)}\lesssim\int |g|M_A w\dd x.
		\]
		This contradicts \cite{CLO17}*{Theorem~1.1} under
		\eqref{E:opt-subcritical} and proves the proposition.
	\end{proof}
	
	We remark that the above Proposition~\ref{P:opt-smooth-subcritical} does not give the necessity of the condition $\mathcal C_A<\infty$, defined in \eqref{E:endpoint-bump} and used in Theorem~\ref{T:smooth-endpoint}, and indeed there is a range of Young functions for which the Fefferman--Stein estimate remains open for the operator $G_{2,\cS}$. An example is the Young function $A(t)=t\log\log(e^e+t)$, which satisfies $\mathcal C_A=\infty$, but is not ruled out by Proposition~\ref{P:opt-smooth-subcritical}.

\end{document}